\documentclass[10pt]{article}

\usepackage[numbers,sort&compress]{natbib}

\usepackage[utf8]{inputenc}
\usepackage[english]{babel}
\usepackage{xcolor}
\usepackage[gen]{eurosym}

\usepackage{amsmath, amssymb, bm}

\usepackage{graphicx}
\usepackage{booktabs}
\usepackage{multirow}
\usepackage{makecell}
\usepackage{enumitem}

\usepackage[margin=1.5in]{geometry}
\makeatletter
\renewcommand\footnoterule{%
  \vspace{0.7em}   
  \hrule width 0.4\columnwidth height 0.4pt
  \kern 0.3em      
}
\makeatother
\usepackage[hang]{footmisc}
\usepackage{float}
\usepackage{needspace}
\usepackage{tabularx}

\usepackage{hyperref}
\hypersetup{
    colorlinks=false,    
    pdfborderstyle={},   
    pdfborder={0 0 0},  
    linkcolor=black,
    citecolor=black,
    filecolor=black,
    urlcolor=black
}

\begin{document}

\definecolor{frontMinMax}{HTML}{2E8B57}
\definecolor{frontMinMin}{HTML}{8C564B}
\definecolor{frontMaxMax}{HTML}{E07B39}
\definecolor{frontMaxMin}{HTML}{7B2CBF}

\title{\textbf{The Pairwise Decision Trap}\\[0.4em]
\large Why Pairwise Trade-Offs Can Be Numerically Defined Yet Decision-Invalid\\[0.4em]
}

\renewcommand{\thefootnote}{\fnsymbol{footnote}}

\author{
E. \"Ozer$^{1}$, A.R.M. Wolfert$^{2}$\thanks{Corresponding author: A.R.M. (Rogier) Wolfert, \texttt{a.r.m.wolfert@tudelft.nl}}\\[0.5em]
\small$^{1}$ Decision Science \& Engineering, Boskalis, The Netherlands\\[-0.3em]
\small$^{2}$ Department of Algorithmics, Faculty of Mathematics and Computer Science\\[-0.3em]
\small Delft University of Technology, The Netherlands
}
\date{}
\maketitle
\renewcommand{\thefootnote}{\arabic{footnote}}

\begin{abstract}
In everyday design–decision making, the Pairwise Decision Trap arises when numerically precise comparisons of alternatives are treated as decision-valid recommendations without establishing the underlying preference-measurement conditions. Although mathematical aggregation may produce definite rankings, these can depend on the numerical representation, the composition of the alternative set, or the sequence of pairwise comparisons rather than the actors' measured preferences. Two illustrative cost–time cases demonstrate how commonly applied linear and nonlinear aggregation methods, represented by the Weighted Arithmetic Mean (WAM) and Weighted Geometric Mean (WGM), can produce conflicting, representation-dependent and potentially non-unique rankings. The underlying problem is measurement-theoretic: preferences are subjective, relational quantities represented on affine scales without an absolute zero, making numerical normalisation alone insufficient for meaningful aggregation. Building on Preference Function Modelling (PFM), the A-FINE Aggregator provides a constructive approach through four requirements for unique, preference-consistent aggregation, implemented within a Linear Preference Space (LPS) using a common, meaningful reference-zero. The findings extend beyond pairwise comparison to multi-criteria decision analysis and multi-objective design–decision optimisation. They reinforce the principle of preference reflection: mathematical correctness does not establish decision validity unless the resulting rankings and optima faithfully reflect measured preferences. Overlooking this distinction in real-world design–decision making may ultimately support suboptimal or even wrong decisions.
\end{abstract}

\section{Position}
\label{sec:position}

Comparing two alternatives is routine in managerial decision-making and engineering design \citep{bazerman2012,Blanchard2021,clemen2013}. A project team may, for example, compare a cheaper but slower design with a more expensive but faster one. The measured costs and times establish the trade-off, but do not establish how much the cost saving is valued relative to the additional time required. At this stage, only criterion-specific ordinal comparisons are possible, as physical quantities measured on different scales cannot be meaningfully added. Indeed, adding physical measurements using dimensionless weights does not resolve the trade-off: even converting time from days to hours can reverse the resulting ranking without changing either alternative. Such pairwise comparisons are not only part of multi-criteria trade-off analysis but are also widely embedded in multi-objective optimisation, where both ordinal and cardinal operations are performed \citep{french2023,Pajasmaa2025GroupDecision,ehrgott2010}. However, to enable meaningful cardinal preference operations, preferences must first be introduced. A preference expresses the relative desirability, value, or utility that a decision maker assigns to an alternative's performance on a particular criterion.Preference functions make this valuation explicit by mapping physical performances onto criterion-specific preference values. Preference is therefore the decisive quantity in engineering design and operations management for multi-criteria and multi-actor decision-making (MCDM). The mathematical foundations of Preference Function Modelling (PFM) are established by Barzilai \citep{Barzilai2010}

Preference is contextual and relational. It is not a physical performance property of an alternative, but an actor's subjective valuation of that alternative relative to a reference. Preference scores therefore have no absolute zero and are represented as points on a one-dimensional affine preference scale, rather than as quantities on a ratio scale. An admissible positive affine transformation changes the numerical origin and unit while preserving the ordering of the scores and the ratios of preference differences. Moreover, even a seemingly absolute \(0\)--\(100\) scale for a single performance criterion remains affine: when explicitly anchored, \(0\) and \(100\) denote the relatively least- and most-preferred reference levels, respectively, rather than absolute amounts of preference \citep{Barzilai2010}. An ordinal judgement between two alternatives establishes which is preferred, but does not, by itself, establish by how much. Thus, a cardinal pairwise comparison of two distinct preference differences on the same affine scale requires at least three evaluated alternatives, or at least two evaluated alternatives with a common, meaningful reference-zero, which serves as an explicit reference level that functions as a third `alternative'. \citep{Barzilai2010,Wolfert2026a}.

We call it the \textbf{Pairwise Decision Trap} when a numerically precise ranking or outranking result is treated as a decision-valid recommendation even though the preference assumptions needed to support it have not been established. The trap lies not in pairwise comparison itself, but in assuming that normalising, weighting and aggregating the performance scores of two alternatives necessarily resolves the trade-off. A common numerical range does not establish that equal increments carry equal preference meaning across criteria, nor does it provide a common, stable and meaningful zero-reference. Without these foundations, a pairwise ranking or outranking procedure may yield a definite result under one numerical representation and a different result under another, even though the underlying alternatives and preference judgements have not changed.

The position of this paper is that preference measurement must precede preference aggregation. Building on the measurement-theoretic foundations of PFM, the A-FINE Aggregator has been developed as a constructive, preference-consistent aggregation algorithm for applied MCDM \citep{Wolfert2026a}. It operationalises the foundations of PFM through four requirements for valid preference aggregation: (1) preference preservation under admissible affine transformations; (2) commensurability of preference differences; (3) a common, stable and meaningful zero-reference; (4) uniqueness of the aggregated preference ordering under equivalent representations. The A-FINE Aggregator forms the common aggregation core of two complementary MCDM methods: TOMAP (Trade-Off Matrix by Aggregated Preferences), for multi-actor and multi-criteria design--decision analysis (MCDA), and IMAP (Integrative Maximisation of Aggregated Preferences), for preference- and performance-driven multi-objective design--decision optimisation (MODO) \citep{Wolfert2026a,Wolfert2026b,Wolfert2023}. See also the Data Availability Statement for further information on the TOMAP and IMAP software.

In the remainder of this paper, A-FINE preference aggregation is used to demonstrate a decision-valid approach to overcoming the Pairwise Decision Trap and to demonstrate that commonly applied linear and nonlinear aggregation methods may produce representation-dependent, preference-inconsistent and potentially non-unique rankings. The numerical examples presented in the Appendix use two cost--time cases, involving two and three alternatives evaluated against two criteria, respectively, to distinguish the effects of physical performance representation, raw preference quantification, scaling and the decision validity of the aggregation operator on the resulting rankings.

\section{A-FINE Preference Aggregation}
\label{sec:tomap}

The fundamental numerically invariant relation on an affine preference scale is the ratio of two preference differences, termed the \textbf{\(k\)-ratio}:

\begin{equation}
\label{eq:kfactor}
k = \frac{p_a-p_b}{p_c-p_d}, \qquad p_c\neq p_d.
\end{equation}

Thus, a cardinal comparison of two distinct preference differences on the same affine scale requires at least three evaluated alternatives or at least two evaluated alternatives with a common, meaningful reference-zero. With only two alternatives and no additional preference calibration, the comparison can establish only an ordinal ordering, but cannot independently determine cardinal preference magnitudes. Once a common, meaningful reference-zero and commensurate preference units have been established, preference differences can be represented in a Linear Preference Space (LPS), where linear operations, including weighted addition, become mathematically meaningful.

Let \(x_{ij}\) denote the performance of alternative \(A_i\) on criterion \(C_j\), and let \(p_{ij}=p_j(x_{ij})\) be its criterion-specific preference. For a specified reference set, let \(\mu_j\) and \(\sigma_j>0\) denote the reference mean and standard deviation of the preference values on criterion \(C_j\). The A-FINE Aggregator, which forms the aggregation basis of TOMAP and IMAP, uses the weighted centroid of \(z\)-normalised preferences, calculated across criteria for each alternative:

\[
z_{ij}=\frac{p_{ij}-\mu_j}{\sigma_j},
\qquad
Z(A_i)=\sum_j w_j z_{ij},
\qquad
w_j\geq 0,\quad \sum_j w_j=1.
\]

Note that the raw preference scores are expressed on an arbitrarily chosen reference interval, here \(p_{ij}\in[0,100]\), where \(0\) and \(100\) represent the relatively least- and most-preferred reference levels, respectively. Any other reference interval could equally have been chosen, such as \(p_{ij}\in[50,60]\), with \(50\) and \(60\) representing the least- and most-preferred reference levels, since both intervals are related by a positive affine transformation that the ordering of preferences and the ratios of preference differences. Because the reference mean and standard deviation transform consistently, the resulting \(z\)-normalised preferences, and therefore the aggregated ranking, remain unchanged. The raw-scale zero must therefore be distinguished from the zero-reference in the LPS: \(p_{ij}=0\) denotes the least-preferred anchor on the raw preference scale, whereas the LPS zero-reference \(z_{ij}=0\) denotes the common reference level, located at the mean of each criterion over the reference set.
Wolfert \citep{Wolfert2026a} formulates four axioms for unique, preference-consistent aggregation: (1) preference preservation under admissible affine transformations; (2) commensurability of preference differences; (3) a common, stable and meaningful zero-reference; and (4) uniqueness of the aggregated preference ordering under equivalent representations. Together, these axioms establish the conditions for mathematically meaningful preference aggregation. The LPS is constructed to satisfy all four requirements. Within this space, the A-FINE Aggregator enables mathematically meaningful linear operations, including weighted summation, while preserving preference differences and ensuring a unique aggregated ordering under equivalent representations. Crucially, the common reference-zero serves as an explicit reference level that functions as a third `alternative', enabling cardinal aggregation of two evaluated alternatives without requiring a third evaluated candidate. Thus, pairwise comparison becomes decision-valid when the underlying preference representation and aggregation satisfy all four axioms. Other linear or nonlinear aggregation procedures, including additive, multiplicative, power-based, logarithmic and distance-based methods, cannot be assumed to yield mathematically meaningful, preference-consistent results unless these conditions are also satisfied.

The numerical examples in the Appendix use A-FINE preference aggregation to obtain unique, preference-consistent rankings that satisfy all four PFM-based aggregation requirements. These ranking results therefore serve as the reference outcomes against which alternative linear and nonlinear aggregation procedures are compared in the tables below. The complete numerical calculations are provided in the Appendix, while the methodological implications are examined in the following sections.\\

\begin{table}[H]
\centering
\caption{Summary of Case 1.}
\begin{tabular}{lc}
\toprule
Method & Result \\
\midrule
Performance WAM & $A_2\succ A_1$ \\
Performance WGM & $A_1\succ A_2$ \\
Preference WAM & $A_2\succ A_1$ \\
Preference WGM & $A_2\succ A_1$ \\
Min--max Preference WAM & $A_1\sim A_2$ \\
Min--max Preference WGM & $A_1\sim A_2$ \\
A-FINE Preference Aggregator & $A_1\sim A_2$ \\
\bottomrule
\end{tabular}
\end{table}

\begin{table}[H]
\centering
\caption{Summary of Case 2.}
\begin{tabular}{lc}
\toprule
Method & Result \\
\midrule
Performance WAM & $A_1\succ A_3\succ A_2$ \\
Performance WGM & $A_3\succ A_2\succ A_1$ \\
Preference WAM & $A_1\succ A_3\succ A_2$ \\
Preference WGM & $A_2\succ A_1\sim A_3$ \\
Min--max Preference WAM & $A_1\succ A_3\succ A_2$ \\
Min--max Preference WGM & $A_2\succ A_1\sim A_3$ \\
Iterative Pairwise min--max WAM & $A_1\succ A_2\succ A_3$ \\
Iterative Pairwise min--max WGM & $A_1\sim A_2\sim A_3$ \\
A-FINE Preference Aggregator & $A_3\succ A_1\succ A_2$ \\
\bottomrule
\end{tabular}
\end{table}

\section{Linear Aggregation Methods}

One of the most commonly used linear aggregation methods in MCDM is the Weighted Arithmetic Mean (WAM). Although WAM is mathematically defined for any set of numerical scores and weights, it does not itself require those scores to be expressed in common physical units or commensurate preference units. Consequently, its linearity does not automatically ensure compliance with the four requirements for preference-consistent aggregation.

In particular, weighted summation is not meaningful when heterogeneous physical units are added directly, or when the underlying preference values lack commensurability and a common, meaningful zero-reference. In such cases, the resulting ranking may reflect the chosen units or numerical representation rather than the decision maker's preferences. Although these requirements are not necessarily satisfied a priori, the following analysis uses WAM to demonstrate how their violation may give rise to the Pairwise Decision Trap and even produce decision-invalid rankings when the alternative set is extended from two to three alternatives.

The results of Cases~1 and~2, presented in the Appendix, can be summarised as follows. In Case~1, WAM applied to physical performances and WAM applied to raw preference scores both yield \(A_2\succ A_1\), whereas WAM applied to min--max-scaled preferences yields \(A_1\sim A_2\). The same two-alternative decision problem therefore produces different rankings depending solely on the numerical representation used. Moreover, WAM applied directly to physical performances is unit-dependent: converting time from days to hours reverses the ranking without changing either alternative or the stated weights. In Case~2, WAM applied to physical performances, raw preferences and min--max-scaled preferences yields the same ranking, \(A_1\succ A_3\succ A_2\). However, this agreement does not establish decision validity, since the ranking differs from the unique, preference-consistent A-FINE ranking, \(A_3\succ A_1\succ A_2\). Furthermore, iterative pairwise min--max WAM yields yet another ranking, \(A_1\succ A_2\succ A_3\).

These results demonstrate three related limitations of WAM, each showing that violating the four requirements for unique, preference-consistent aggregation may lead to decision-invalid rankings. Consequently, neither WAM nor any other linear aggregation operator can be assumed to provide valid preference aggregation unless these requirements are satisfied.\\

First, different numerical representations of the same decision problem can produce different rankings under WAM, even though the underlying alternatives and criterion weights remain unchanged. The resulting ranking is therefore not uniquely determined by the decision problem itself, but depends on the chosen representation. While the examples demonstrate only three different numerical representations, an indefinitely large number of numerical aggregation outcomes is possible through changes in performance units and numerical scales. Without preference-consistent measurement and aggregation, WAM therefore cannot establish a decision-valid ranking, particularly in pairwise comparisons.\\

Second, pairwise min--max-scaled WAM may initially appear to resolve this problem. In a two-alternative, two-criterion trade-off, one alternative performs better on one criterion and worse on the other. Without additional cardinal preference information, only this ordinal relationship is established. With equal criterion weights, pairwise min--max scaling yields indifference, which appears consistent with the absence of a justified cardinal preference between the alternatives. However, this apparent consistency does not establish the validity of the aggregation procedure. When the decision problem is extended from two to three alternatives, min--max-scaled WAM produces a definite ranking that differs from the A-FINE ranking. Although min--max scaling preserves the ordering of preferences within each criterion, it does not, by itself, establish commensurability of preference differences or a common, stable and meaningful zero-reference. Consequently, it cannot guarantee a unique, preference-consistent ranking. In contrast, the A-FINE Aggregator satisfies all four requirements for preference-consistent aggregation.\\

Third, the problem becomes particularly apparent when pairwise min--max-scaled WAM is applied successively to reconstruct an overall ranking. Pairwise comparison and outranking are commonly used in multi-criteria decision analysis (MCDA) and multi-objective optimisation (MOO) to evaluate alternatives and support decision-making \citep{kumar2021handbook,Pajasmaa2025GroupDecision}. However, Case~2 demonstrates that aggregating separately normalised pairs can produce a different overall ranking from evaluating the complete set of alternatives. Thus, even within the same linear aggregation method, the outcome may depend on whether alternatives are evaluated jointly or through successive pairwise comparisons.

\section{Non-Linear Aggregation Methods}

The Weighted Geometric Mean (WGM) is a commonly used nonlinear aggregation method in MCDM, alongside various power-based, logarithmic and distance-based approaches. As demonstrated for linear aggregation, mathematical admissibility does not automatically establish preference consistency. Nonlinear aggregation, however, introduces an additional limitation. Whereas a weighted sum preserves the ranking under a common positive affine transformation of all preference scores, products and powers generally do not: merely shifting the origin of an affine preference scale can change the WGM ranking. 

Moreover, preference values are points on an affine scale without an absolute zero, rather than physical distances or ratio-scale quantities. Consequently, multiplicative and distance-based aggregation may produce mathematically correct but decision-invalid rankings when the underlying preference-measurement requirements are not satisfied. The following analysis uses WGM to demonstrate how these limitations may give rise to the Pairwise Decision Trap and produce preference-inconsistent rankings when the alternative set is extended from two to three alternatives.

The WGM results of Cases~1 and~2, presented in the Appendix, can be summarised as follows. In Case~1, WGM applied to physical performances yields \(A_1\succ A_2\), whereas WGM applied to raw preference scores yields \(A_2\succ A_1\). The same two-alternative decision problem therefore produces opposite rankings depending solely on whether physical performances or preference scores are aggregated. WGM applied to min--max-scaled preferences yields \(A_1\sim A_2\), because each alternative receives a zero score on one criterion and the weighted product therefore becomes zero for both alternatives. In Case~2, WGM applied to physical performances yields \(A_3\succ A_2\succ A_1\), whereas WGM applied to raw and min--max-scaled preferences both yield \(A_2\succ A_1\sim A_3\). This agreement between the two preference-based WGM variants does not establish decision validity, since their ranking differs from the unique, preference-consistent A-FINE ranking, \(A_3\succ A_1\succ A_2\). Furthermore, iterative pairwise min--max WGM yields \(A_1\sim A_2\sim A_3\), as every pairwise comparison again produces zero-valued weighted products.

The WGM results reveal an additional limitation beyond the three principal limitations already identified for WAM. Whereas linear aggregation of commensurate preference differences becomes meaningful within the LPS, nonlinear operations such as multiplying or exponentiating affine preference values are not automatically meaningful, even when a common reference-zero has been established. The resulting rankings may therefore depend not only on the numerical representation and reference set, but also on operations that are not justified by the underlying preference scale. Consequently, neither WGM nor other nonlinear aggregation operators can be assumed to produce unique, preference-consistent rankings. Without preference-consistent measurement and aggregation, WGM therefore cannot establish a decision-valid ranking, particularly in pairwise comparisons.

\section{Conclusions}
\label{sec:conclusions}

These findings demonstrate the Pairwise Decision Trap for both linear and nonlinear aggregation methods, illustrated here by WAM and WGM, respectively. A numerically definite ranking may appear decision-valid while remaining dependent on the numerical representation, the composition of the alternative set, or the sequence of pairwise evaluations. Moreover, nonlinear aggregation introduces an additional measurement-theoretic problem: operations such as multiplication and exponentiation are not automatically meaningful on affine preference scales, even when preference differences are commensurate.

The underlying problem extends beyond the choice of aggregation operator. Preferences, whether expressed as value or utility, are subjective evaluations by actors rather than physical quantities with an absolute zero. In physics, potential differences (e.g. gravitational potential energy) can be measured relative to a single, consistently chosen reference level. For subjective preferences, however, no absolute zero exists that is inherently common to all criteria and actors. A common, meaningful reference-zero must therefore be established through preference measurement rather than simply assigned numerically. However, unlike an arbitrarily assigned numerical origin, a common preference reference must be established through preference measurement to ensure that the resulting aggregation reflects the actors' preferences. The Linear Preference Space (LPS) provides the mathematical representation for this purpose, while the A-FINE Aggregator operationalises the four requirements for unique, preference-consistent aggregation. It forms the common aggregation core of TOMAP for multi-criteria, multi-actor design--decision evaluation and IMAP for integrated group design--decision optimisation. Together, these foundations safeguard the \textbf{principle of preference reflection}: the numerical model must represent the underlying design--decision problem and its measured preferences, rather than merely implement a mathematically admissible operator that may produce misleading results.

The problem is therefore neither pairwise comparison itself nor the mathematical computability of an aggregation operator, but the application of aggregation without establishing the preference-measurement and aggregation conditions required for a unique, preference-consistent decision outcome. This is particularly relevant to pairwise-based outranking procedures, where successive comparisons may produce an apparently definitive ordering without preserving a common preference representation.

Importantly, these conclusions are not restricted to pairwise comparisons. As the numerical examples demonstrate, the same decision-validity problem can arise when evaluating complete sets of alternatives. More generally, MCDM, encompassing both multi-criteria decision analysis (MCDA) and multi-objective design--decision optimisation (MODO), may produce decision-invalid rankings whenever the applied aggregation procedures fail to satisfy the four requirements for unique, preference-consistent aggregation. Mathematical correctness alone does not establish decision validity, which requires rankings and optima to reflect measured preferences through preference-consistent aggregation.

Overlooking the principle of preference reflection presented here in real-world design--decision making can have far-reaching consequences: mathematically valid evaluations and optimisations may ultimately support suboptimal or even wrong decisions.

\section*{Data Availability Statement}

The contemporary Preferendus software environment comprises Preferendus-TOMAP and Preferendus-IMAP, both of which use A-FINE's unique, decision-valid preference aggregation method to generate preference-consistent design--decision support. The software is publicly available through the following GitHub organisations:

\noindent
\url{https://github.com/Preferendus} and
\url{https://github.com/TUDelft-IMAP-IGS}.

\begingroup \small \setlength{\itemsep}{0pt} \setlength{\parskip}{0pt} \setlength{\parsep}{0pt}

\endgroup

\clearpage
\appendix
\setcounter{secnumdepth}{2}
\setcounter{table}{0}
\renewcommand{\thetable}{\thesection.\arabic{table}}
\setlength{\parskip}{0.3\baselineskip}
\setlength{\abovedisplayskip}{0.6\baselineskip}
\setlength{\belowdisplayskip}{0.6\baselineskip}
\setlength{\abovedisplayshortskip}{0.3\baselineskip}
\setlength{\belowdisplayshortskip}{0.3\baselineskip}
\setlength{\textfloatsep}{1.2\baselineskip}
\setlength{\intextsep}{1.2\baselineskip}

\section{Illustrative Numerical Comparison of WAM, WGM and A-Fine Aggregator}

The following two examples illustrate how different aggregation operators can produce different rankings for the same decision problem. In particular, they show that WAM, WGM and min--max-scaled aggregation may produce inconsistent and non-unique rankings across different numerical representations. In contrast, the A-FINE Aggregator uses the weighted centroid of $z$-normalised preferences to establish a unique, preference-consistent ranking within the Linear Preference Space (LPS), which may identify a different winner or yield indifference. Note that the (raw) preference scores lie within the chosen reference interval \([0,100]\), where \(0\) and \(100\) represent the relatively least- and most-preferred reference levels, respectively.

\Needspace{8\baselineskip}
\subsection{Case 1: $2\times2$ Trade-Off}

\Needspace{12\baselineskip}
\subsubsection{Physical Performances and Preference Mapping}

The physical performances are mapped onto criterion-specific preference values using two linear preference functions. For cost, expressed in k\euro{}, and time, expressed in days, these are:

\[
p_C(C)=210-2C,
\]

\[
p_T(T)=100-5T.
\]

\begin{table}[H]
\centering
\caption{Physical performances and preference mapping for Case 1.}

\begin{tabular}{@{}lcccc@{}}
\toprule
Alternative & Cost $C$ (k\euro{}) & Time $T$ (days) & $p_C(C)$ & $p_T(T)$ \\
\midrule
$A_1$ & 85 & 8 & 40 & 60 \\
$A_2$ & 70 & 12 & 70 & 40 \\
\bottomrule
\end{tabular}

\end{table}

The criterion weights are:

\[
w_C=w_T=0.5.
\]

\Needspace{7\baselineskip}
\subsubsection{A. WAM on Physical Performances}

\[
W_f(A_1)
=
0.5(85)+0.5(8)
=
46.5,
\]

\[
W_f(A_2)
=
0.5(70)+0.5(12)
=
41.
\]

\Needspace{4\baselineskip}
Because lower physical values are preferred:

\[
\boxed{
A_2\succ A_1
}
\]

\Needspace{7\baselineskip}
\subsubsection{B. WGM on Physical Performances}

\[
WGM_f(A_1)
=
\sqrt{85\cdot 8}
=
26.08,
\]

\[
WGM_f(A_2)
=
\sqrt{70\cdot 12}
=
28.98.
\]

\Needspace{4\baselineskip}
Because lower physical values are preferred:

\[
\boxed{
A_1\succ A_2
}
\]

Thus WAM and WGM already disagree when directly applied to the physical performances.

\Needspace{7\baselineskip}
\subsubsection{C. WAM on Raw Preferences}

\[
WAM_p(A_1)
=
\frac{40+60}{2}
=
50,
\]

\[
WAM_p(A_2)
=
\frac{70+40}{2}
=
55.
\]

\Needspace{4\baselineskip}
Therefore:

\[
\boxed{
A_2\succ A_1
}
\]

\Needspace{7\baselineskip}
\subsubsection{D. WGM on Raw Preferences}

\[
WGM_p(A_1)
=
\sqrt{40\cdot60}
=
48.99,
\]

\[
WGM_p(A_2)
=
\sqrt{70\cdot40}
=
52.92.
\]

\Needspace{4\baselineskip}
Hence:

\[
\boxed{
A_2\succ A_1
}
\]

\Needspace{7\baselineskip}
\subsubsection{E. Min--Max Scaling}

Applying criterion-wise min--max scaling gives:

\[
A_1=(40,60)
\longrightarrow
(0,100),
\]

\[
A_2=(70,40)
\longrightarrow
(100,0).
\]

\Needspace{7\baselineskip}
\subsubsection{F. WAM on Min--Max Preferences}

\[
WAM_{mm}(A_1)
=
50,
\]

\[
WAM_{mm}(A_2)
=
50.
\]

\Needspace{4\baselineskip}
Thus:

\[
\boxed{
A_1\sim A_2
}
\]

\Needspace{7\baselineskip}
\subsubsection{G. WGM on Min--Max Preferences}

\[
WGM_{mm}(A_1)
=
\sqrt{0\cdot100}
=
0,
\]

\[
WGM_{mm}(A_2)
=
\sqrt{100\cdot0}
=
0.
\]

\Needspace{4\baselineskip}
Hence:

\[
\boxed{
A_1\sim A_2
}
\]

\Needspace{10\baselineskip}
\subsubsection{H. A-Fine Preference Aggregation}

For criterion 1:

\[
40\rightarrow-1,
\qquad
70\rightarrow+1.
\]

For criterion 2:

\[
60\rightarrow+1,
\qquad
40\rightarrow-1.
\]

\Needspace{4\baselineskip}
Thus:

\[
A_1=(-1,+1),
\]

\[
A_2=(+1,-1).
\]

The weighted centroids are:

\[
Z(A_1)
=
0,
\]

\[
Z(A_2)
=
0.
\]

\Needspace{4\baselineskip}
Therefore:

\[
\boxed{
A_1\sim A_2
}
\]

\Needspace{12\baselineskip}
\subsubsection{Summary of Case 1}

\begin{table}[H]

\centering
\caption{Summary of Case 1.}

\begin{tabular}{lc}

\toprule
Method & Result \\
\midrule
Performance WAM & $A_2\succ A_1$ \\
Performance WGM & $A_1\succ A_2$ \\
Preference WAM & $A_2\succ A_1$ \\
Preference WGM & $A_2\succ A_1$ \\
Min--max Preference WAM & $A_1\sim A_2$ \\
Min--max Preference WGM & $A_1\sim A_2$ \\
A-Fine Preference Aggregator & $A_1\sim A_2$ \\
\bottomrule

\end{tabular}

\end{table}

\Needspace{8\baselineskip}
\subsection{Case 2: $3\times2$ Trade-Off}

\Needspace{12\baselineskip}
\subsubsection{Physical Performances and Preference Mapping}

The physical performances are mapped onto criterion-specific preference values using two linear preference functions. For cost, expressed in k\euro{}, and time, expressed in days, these are:

\[
p_C(C)=200-2C,
\]

\[
p_T(T)=100-5T.
\]

\begin{table}[H]

\centering
\caption{Physical performances and preference mapping for Case 2.}

\begin{tabular}{@{}lcccc@{}}
\toprule
Alternative & Cost $C$ (k\euro{}) & Time $T$ (days) & $p_C(C)$ & $p_T(T)$ \\
\midrule
$A_1$ & 50 & 20 & 100 & 0 \\
$A_2$ & 99.5 & 3.6 & 1 & 82 \\
$A_3$ & 100 & 0 & 0 & 100 \\
\bottomrule
\end{tabular}

\end{table}

The criterion weights are:

\[
w_C=0.51,
\qquad
w_T=0.49.
\]

\Needspace{9\baselineskip}
\subsubsection{A. WAM on Physical Performances}

\[
W_f(A_1)
=
35.30,
\]

\[
W_f(A_2)
=
52.509,
\]

\[
W_f(A_3)
=
51.00.
\]

\Needspace{4\baselineskip}
Because lower physical values are preferred:

\[
\boxed{
A_1\succ A_3\succ A_2
}
\]

\Needspace{10\baselineskip}
\subsubsection{B. WGM on Physical Performances}

\[
WGM_f(A_1)
=
50^{0.51}20^{0.49}
\approx
31.9,
\]

\[
WGM_f(A_2)
=
99.5^{0.51}3.6^{0.49}
\approx
19.6,
\]

\[
WGM_f(A_3)
=
100^{0.51}0^{0.49}
=
0.
\]

\Needspace{4\baselineskip}
Because lower physical values are preferred:

\[
\boxed{
A_3\succ A_2\succ A_1
}
\]

The zero time value collapses the product.

\Needspace{9\baselineskip}
\subsubsection{C. WAM on Raw Preferences}

\[
W_p(A_1)
=
51.00,
\]

\[
W_p(A_2)
=
40.69,
\]

\[
W_p(A_3)
=
49.00.
\]

\Needspace{4\baselineskip}
Therefore:

\[
\boxed{
A_1\succ A_3\succ A_2
}
\]

\Needspace{9\baselineskip}
\subsubsection{D. WGM on Raw Preferences}

\[
WGM_p(A_1)
=
100^{0.51}0^{0.49}
=
0,
\]

\[
WGM_p(A_2)
=
1^{0.51}82^{0.49}
\approx
8.67,
\]

\[
WGM_p(A_3)
=
0^{0.51}100^{0.49}
=
0.
\]

\Needspace{4\baselineskip}
Hence:

\[
\boxed{
A_2\succ A_1\sim A_3
}
\]

\Needspace{8\baselineskip}
\subsubsection{E. Min--Max Scaling}

The raw preference vectors already contain criterion minima and maxima:

\[
(100,0),
\qquad
(1,82),
\qquad
(0,100).
\]

\Needspace{4\baselineskip}
Therefore:

\[
P_{mm}=P.
\]

\Needspace{6\baselineskip}
\subsubsection{F. WAM on Min--Max Preferences}

The result is identical to the raw-preference WAM:

\[
\boxed{
A_1\succ A_3\succ A_2
}
\]

\Needspace{6\baselineskip}
\subsubsection{G. WGM on Min--Max Preferences}

The result is identical to the raw-preference WGM:

\[
\boxed{
A_2\succ A_1\sim A_3
}
\]

\Needspace{12\baselineskip}
\subsubsection{H. Iterative Pairwise Min--Max WAM and WGM}

To come to a full set evaluation, it's done by iterative steps of only pairwise comparisons using the WAM and WGM:

\[
A_1\text{ vs.\ }A_2:\quad
A_1=(100,0),\quad A_2=(0,100),
\]

\[
A_1\text{ vs.\ }A_3:\quad
A_1=(100,0),\quad A_3=(0,100),
\]

\[
A_2\text{ vs.\ }A_3:\quad
A_2=(100,0),\quad A_3=(0,100).
\]

\Needspace{6\baselineskip}
With WAM, the alternative scaled to \((100,0)\) scores \(51.00\) and the alternative scaled to \((0,100)\) scores \(49.00\). Hence \(A_1\succ A_2\), \(A_1\succ A_3\), and \(A_2\succ A_3\):

\[
\boxed{
A_1\succ A_2\succ A_3
}
\]

\Needspace{8\baselineskip}
With WGM, the pairwise-normalised cost and time scores give the following products:

\[
\begin{array}{@{}l@{\qquad}l@{\qquad}l@{}}
\text{Pair} & \text{First alternative} & \text{Second alternative} \\
A_1\text{ vs.\ }A_2 & A_1:\;100^{0.51}0^{0.49}=0 & A_2:\;0^{0.51}100^{0.49}=0 \\
A_1\text{ vs.\ }A_3 & A_1:\;100^{0.51}0^{0.49}=0 & A_3:\;0^{0.51}100^{0.49}=0 \\
A_2\text{ vs.\ }A_3 & A_2:\;100^{0.51}0^{0.49}=0 & A_3:\;0^{0.51}100^{0.49}=0
\end{array}
\]

\Needspace{4\baselineskip}
The three separate two-alternative comparisons therefore give:

\[
\boxed{
A_1\sim A_2,\qquad A_1\sim A_3,\qquad A_2\sim A_3
}
\]

\Needspace{10\baselineskip}
\subsubsection{I. A-Fine Preference Aggregation}

$z$-normalization yields:

\[
A_1=(1.414,-1.394),
\]

\[
A_2=(-0.696,0.490),
\]

\[
A_3=(-0.718,0.904).
\]

The weighted centroids are:

\[
Z_1\approx0.038,
\]

\[
Z_2\approx-0.115,
\]

\[
Z_3\approx0.077.
\]

\Needspace{4\baselineskip}
Therefore:

\[
\boxed{
A_3\succ A_1\succ A_2
}
\]

\Needspace{12\baselineskip}
\subsubsection{Summary of Case 2}

\begin{table}[H]

\centering
\caption{Summary of Case 2.}

\begin{tabular}{lc}

\toprule
Method & Result \\
\midrule
Performance WAM & $A_1\succ A_3\succ A_2$ \\
Performance WGM & $A_3\succ A_2\succ A_1$ \\
Preference WAM & $A_1\succ A_3\succ A_2$ \\
Preference WGM & $A_2\succ A_1\sim A_3$ \\
Min--max Preference WAM & $A_1\succ A_3\succ A_2$ \\
Min--max Preference WGM & $A_2\succ A_1\sim A_3$ \\
Iterative Pairwise min--max WAM & $A_1\succ A_2\succ A_3$ \\
Iterative Pairwise min--max WGM & $A_1\sim A_2\sim A_3$ \\
A-Fine Preference Aggregator & $A_3\succ A_1\succ A_2$ \\
\bottomrule

\end{tabular}

\end{table}

\end{document}